\documentclass[11pt,a4paper]{article}
\usepackage[T1]{fontenc}
\usepackage{lmodern,amsmath,amssymb,amsthm,microtype}
\usepackage[margin=24mm,top=21mm,bottom=20mm]{geometry}
\usepackage[unicode,hidelinks,
  pdftitle={The integrity of the hypercube},
  pdfauthor={Julia Kozik and Andrzej \.Zak}]{hyperref}
\newcommand{\doi}[2]{\href{https://doi.org/#1}{#2}}
\newtheorem{theorem}{Theorem}
\newcommand{\rev}[1]{#1}
\newcommand{\joined}[1]{\mathrel{#1}}
\begin{document}
\begin{center}
  {\LARGE\bfseries The integrity of the hypercube\par}
  \vspace{13pt}
  {\large Julia Kozik\qquad Andrzej \.Zak\par}
  \vspace{4pt}
  {\itshape AGH University of Krakow\par}
\end{center}

\begin{abstract}
The vertex integrity of a graph $G$ is the minimum, over all
$S\subseteq V(G)$, of the sum of $|S|$ and the order of a largest
component of $G-S$. We prove that the vertex integrity of the
$n$-dimensional hypercube $Q_n$ is $\Theta(2^n\sqrt{(\log n)/n})$, matching
the upper bound of Balogh, M\'esz\'aros and Wagner.
\end{abstract}

\section{Introduction}

Barefoot, Entringer and Swart~\cite{BES} introduced vertex integrity as
a measure of the vulnerability of a network to vertex failures. For a graph $G$, let
$M(G)$ denote the order of a largest component of $G$, with
$M(\varnothing)=0$. The \emph{vertex integrity} of $G$ is
\[
 I(G)=\min_{S\subseteq V(G)}\bigl(|S|+M(G-S)\bigr).
\]

The $n$-dimensional hypercube $Q_n$ has vertex set $\{0,1\}^n$, with two
vertices adjacent if they differ in exactly one coordinate. Deleting all
vertices with an even number of ones leaves $2^{n-1}$ isolated vertices.
Thus $I(Q_n)\le 2^{n-1}+1$. In 1988, Goddard and
Swart~\cite[Conjecture~8.2]{GS} proposed that equality holds for every
$n\ge 1$.

In 1991, Beineke, Goddard, Hamburger, Kleitman, Lipman and
Pippert~\cite{cube} disproved this conjecture. They obtained the bounds
\[
 c\,\frac{2^n}{\sqrt n}\le I(Q_n)\le C\,\frac{2^n\log n}{\sqrt n}
\]
for some absolute constants $c,C>0$ and all sufficiently large $n$.
Their lower bound follows from a separator theorem of Kleitman~\cite{K}.
When $n$ is a power of two, their construction for the upper bound
deletes Hamming spheres of radius $n/2$ whose centres are pairwise at
distance $n/2$.

In 2018, Balogh, M\'esz\'aros and Wagner~\cite{BMW} improved the upper bound to
\[
 I(Q_n)=O\!\left(2^n\sqrt{\frac{\log n}{n}}\right)
\]
by successively removing spheres of radius $n/2-\Theta(\sqrt{n\log n})$
with suitably chosen centres. The upper and lower bounds then differed
by a factor of order $\sqrt{\log n}$. Nenadov, Sawhney, Sudakov
and Wagner~\cite[p.~11]{NSSW} asked for the precise asymptotics of $I(Q_n)$.

The lower bound of Beineke et al.\ also has an application to fault tolerance.
Przyby\l o and \.Zak~\cite[Theorem~5]{PZ} used it to show that if a graph
$G$ contains a copy of $Q_n$ after the deletion of any one vertex, then
$|E(G)|-|E(Q_n)|=\Omega(2^n/\sqrt n)$.

We close the gap by proving a lower bound that matches the upper bound
of Balogh, M\'esz\'aros and Wagner up to a constant factor.

\begin{theorem}\label{thm:main}
For the $n$-dimensional hypercube $Q_n$, as $n\to\infty$,
\[
 I(Q_n)=\Theta\!\left(2^n\sqrt{\frac{\log n}{n}}\right).
\]
\end{theorem}

\noindent
It remains open whether $I(Q_n)/(2^n\sqrt{(\log n)/n})$ converges as
$n\to\infty$ and, if so, what its limit is.

\newpage
\section{Proof of Theorem~\ref{thm:main}}

Kleitman~\cite{K} proved that for every $k\ge 1$ and every
$T\subseteq V(Q_k)$,
\[
 M(Q_k-T)\le 2^{k-1}
 \quad\Longrightarrow\quad
 |T|\ge\binom{k}{\lfloor k/2\rfloor}.
\]
This bound is sharp. Deleting all vertices with exactly $\lfloor k/2\rfloor$
ones leaves no component with more than half the vertices of the cube.
The proportion of vertices deleted in this example is asymptotic to
$\sqrt{2/(\pi k)}$ as $k\to\infty$.

\begin{proof}
Balogh, M\'esz\'aros and Wagner~\cite{BMW} proved the upper bound.
For the lower bound, put $N=2^n$ and fix $S\subseteq V(Q_n)$. Let $C_1,\ldots,C_r$
be the vertex sets of the components of $Q_n-S$ and write
$\alpha_i=|C_i|/N$. We may assume $\alpha_i\le n^{-1/4}$ for every $i$,
since $n^{-1/4}/\sqrt{(\log n)/n}\to\infty$ and a larger component
alone would give the desired bound.

Include each coordinate in $J\subseteq\{1,\ldots,n\}$ independently
with probability $p=32/\log_2 n$, taking $n$ large enough that $p<1$.
Form a random subcube $H$ by leaving the coordinates in $J$ free and
fixing the others to independent uniform bits. Identify $H$ with its
vertex set and let $K=\dim H=|J|\sim\mathrm{Bin}(n,p)$. Given $H$, choose $x,y$
independently and uniformly from $H$.

Fix $u\in\{0,1\}^n$ and $J_0\subseteq\rev{\{1,\ldots,n\}}$.
Conditional on $J=J_0$, \rev{we have $x=u$ if and only if}
the $n-|J_0|$ bits fixed when choosing $H$ \rev{agree} with $u$
outside $J_0$ and the $|J_0|$ bits chosen independently when
selecting $x$ from $H$ \rev{agree} with $u$ on $J_0$. Thus
\begin{equation}\label{eq:uniform}
 \Pr(x=u\mid J=J_0)=2^{-(n-|J_0|)}2^{-|J_0|}=2^{-n}.
\end{equation}
Since \rev{\eqref{eq:uniform} holds} for every $J_0$,
it follows that $x$ is uniform on $Q_n$ and independent of $J$.

Consequently, conditional on $x$, each coordinate belongs
to $J$ independently with probability $p$.
If $j\notin J$, then $y_j=x_j$, whereas if $j\in J$,
then $y_j$ is a uniform random bit independent of $x_j$.

To determine the correlation parameter, put
$X_j=2x_j-1$ \rev{and} $Y_j=2y_j-1$.
Since both $X_j$ and $Y_j$ are uniformly distributed
on $\{-1,1\}$, they have mean zero and variance one.
Hence their correlation \rev{$\rho$} is $\mathbb E[X_jY_j]$.

If $j\notin J$, then $X_jY_j=1$, while conditional
on $j\in J$, the variables $X_j$ and $Y_j$ are independent
and have mean zero. Therefore,
\begin{equation}\label{eq:rho}
 \rho=\mathbb E[X_jY_j]
 \joined{=}(1-p)\mathbb E[X_jY_j\mid j\notin J]+p\mathbb E[X_jY_j\mid j\in J]
 \joined{=}(1-p)\cdot1+p\cdot0\joined{=}1-p.
\end{equation}
\rev{By construction,} the pairs $(X_j,Y_j)$ are \rev{mutually} independent
\rev{and $\Pr(y_j\ne x_j\mid x)=p/2=(1-\rho)/2$}.

By the small-set expansion theorem~\cite[p.~264]{OD},
for any $A\subseteq V(Q_n)$ \rev{with $\alpha=|A|/N$},
\begin{equation}\label{eq:expansion}
 \Pr(x,y\in A)\le \alpha^{2/(1+\rho)}.
\end{equation}
Applying \rev{\eqref{eq:expansion}} to each $C_i$ \rev{and using~\eqref{eq:rho}}, we obtain
\begin{equation}\label{eq:component}
 \Pr(x,y\in C_i)\le \alpha_i^{2/(1+\rho)}=\alpha_i^{2/(2-p)}
 \joined{=}\alpha_i^{1+p/(2-p)}\le \alpha_i^{1+p/2}\le \alpha_i n^{-p/8},
\end{equation}
where the last two inequalities follow from
$p/(2-p)\ge p/2$ and $\alpha_i\le n^{-1/4}$, respectively.

Put $Z_i=|C_i\cap H|/|H|$.
Since $x$ and $y$ are chosen independently and uniformly
from $H$, we have
\begin{equation}\label{eq:conditional}
 \Pr(x,y\in C_i\mid H)=\Pr(x\in C_i\mid H)\Pr(y\in C_i\mid H)=Z_i^2.
\end{equation}
By the law of total probability, averaging \rev{\eqref{eq:conditional}}
over all possible choices of $H$, we obtain
\begin{equation}\label{eq:moment}
 \Pr(x,y\in C_i)=\mathbb E\bigl[\Pr(x,y\in C_i\mid H)\bigr]=\mathbb E[Z_i^2].
\end{equation}
\newpage
\noindent
\rev{Using~\eqref{eq:moment}, \eqref{eq:component} and} linearity of expectation,
\rev{we obtain}
\begin{equation}\label{eq:sum}
 \mathbb E\left[\sum_i Z_i^2\right]=\sum_i\mathbb E[Z_i^2]
 \joined{=}\sum_i\Pr(x,y\in C_i)\joined{\le}n^{-p/8}\sum_i\alpha_i
 \joined{\le}n^{-p/8}=2^{-(p/8)\log_2 n}=\frac1{16},
\end{equation}
where we used the fact that $\sum_i\alpha_i\rev{{}=(N-|S|)/N}\le1$
and our choice of $p=32/\log_2 n$.

If some $Z_i>1/2$, then $\sum_i Z_i^2>1/4$.
By Markov's inequality\rev{,~\eqref{eq:sum} and $\mathbb E K=np$},
\begin{equation}\label{eq:markov}
 \Pr(\exists i: Z_i>1/2)\le 4\mathbb E\sum_i Z_i^2\le\tfrac14,
 \qquad
 \Pr(K>2np)\le\frac{\mathbb E K}{2np}=\tfrac12.
\end{equation}
\rev{Let} $\mathcal G=\{K\le2np,\ Z_i\le1/2\text{ for all }i\}$.
By the union bound \rev{and~\eqref{eq:markov}},
\begin{equation}\label{eq:event}
 \rev{\Pr(\mathcal G)\ge 1-\tfrac14-\tfrac12=\tfrac14.}
\end{equation}

On $\mathcal G$, each component of $Q_n[H\setminus S]$ lies in some
$C_i\cap H$\rev{, where}
\[
 \rev{|C_i\cap H|=Z_i|H|\le{}}\tfrac12|H|=2^{K-1}.
\]
By Kleitman's theorem~\cite{K} \rev{applied to $Q_n[H]\cong Q_K$
and the set $S\cap H$}, we obtain
\begin{equation}\label{eq:kleitman}
 |S\cap H|\ge\binom{K}{\lfloor K/2\rfloor}.
\end{equation}
This also holds for $K=0$, since the only vertex
of $H$ must then belong to $S$.
By \rev{\eqref{eq:kleitman},} Stirling's formula and \rev{$K\le 2np$},
there exists an absolute constant $c>0$ such that\rev{, on $\mathcal G$,}
\begin{equation}\label{eq:density}
 \frac{|S\cap H|}{|H|}\ge 2^{-K}\binom{K}{\lfloor K/2\rfloor}
 \ge \frac{c}{\sqrt{K+1}}\ge \frac{c}{\sqrt{2np+1}}.
\end{equation}

Finally, since $x$ is uniform on $Q_n$ \rev{by~\eqref{eq:uniform}} and,
conditionally on $H$, uniform on $H$, we obtain
\begin{equation}\label{eq:lower}
 \frac{|S|}{N}=\Pr(x\in S)=\mathbb E\left[\frac{|S\cap H|}{|H|}\right]
 \joined{\ge}\Pr(\mathcal G)\,\mathbb E\left[\frac{|S\cap H|}{|H|}
 \,\middle|\,\mathcal G\right]\joined{\ge}\frac{c\Pr(\mathcal G)}{\sqrt{2np+1}}
 =\Omega\left(\sqrt{\frac{\log n}{n}}\right),
\end{equation}
where the first inequality follows from \rev{$|S\cap H|/|H|\ge0$}
and the second
from \rev{\eqref{eq:density}}.
\rev{The last estimate uses~\eqref{eq:event} and $p=32/\log_2 n$.}
\end{proof}

\section*{Declaration of generative AI use}
The authors used ChatGPT (OpenAI) to help develop and check the
probabilistic proof, review the literature, and draft and revise the
manuscript. The authors take full responsibility for the mathematical
arguments and the content of the paper.


\begingroup
\footnotesize
\begin{thebibliography}{8}
\setlength{\itemsep}{1.5pt}
\setlength{\parsep}{0pt}
\bibitem{BMW} J.~Balogh, T.~M\'esz\'aros and A.~Zs.~Wagner,
\href{https://doi.org/10.1016/j.dam.2018.03.086}{Two results about the hypercube},
\emph{Discrete Appl. Math.} \textbf{247} (2018), 322--326.
\bibitem{K} D.~J.~Kleitman,
\href{https://doi.org/10.1016/0012-365X(86)90013-0}{On a problem of Yuzvinsky on separating the $n$-cube},
\emph{Discrete Math.} \textbf{60} (1986), 207--213.
\bibitem{OD} R.~O'Donnell, \href{https://arxiv.org/abs/2105.10386}{\emph{Analysis of Boolean Functions}},
Cambridge University Press, 2014, revised 2021.
\bibitem{BES}
C.~A.~Barefoot, R.~Entringer and H.~C.~Swart,
\href{https://combinatorialpress.com/jcmcc-articles/volume-001/vulnerability-in-graphs-a-comparative-survey/}{Vulnerability in graphs---a comparative survey},
\emph{J. Combin. Math. Combin. Comput.} \textbf{1} (1987), 13--22.
\bibitem{GS}
W.~D.~Goddard and H.~C.~Swart,
\href{https://combinatorialpress.com/jcmcc-articles/volume-004/on-the-integrity-of-combinations-of-graphs/}{On the integrity of combinations of graphs},
\emph{J. Combin. Math. Combin. Comput.} \textbf{4} (1988), 3--18.
\bibitem{cube}
L.~W.~Beineke, W.~Goddard, P.~Hamburger, D.~J.~Kleitman, M.~J.~Lipman
and R.~E.~Pippert,
\href{https://combinatorialpress.com/jcmcc-articles/volume-009/the-integrity-of-the-cube-is-small/}{The integrity of the cube is small},
\emph{J. Combin. Math. Combin. Comput.} \textbf{9} (1991), 191--193.
\bibitem{NSSW}
R.~Nenadov, M.~Sawhney, B.~Sudakov and A.~Zs.~Wagner,
\doi{10.37236/9074}{Bounded degree spanners of the hypercube},
\emph{Electron. J. Combin.} \textbf{27} (2020), no.~3, Paper No.~3.3.
\bibitem{PZ}
J.~Przyby\l o and A.~\.Zak,
\doi{10.37236/8376}{Largest component and node fault tolerance for grids},
\emph{Electron. J. Combin.} \textbf{28} (2021), no.~1, Paper No.~1.44.
\end{thebibliography}
\endgroup
\end{document}